***Article type: Research article***

# Refined results on optimality conditions and sensitivity analysis in parametric nearly convex minimax programming

Nguyen Van Tuyen[a*], Luu Thi Thu Huyen[a,b], Nguyen Huy Hung[a], Nguyen Van Hao[a]

*[a]Hanoi Pedagogical University 2, Phu Tho, Vietnam*
*[b] Hung Vuong University, Phu Tho, Vietnam*

**Abstract**

This paper investigates a class of parametric discrete minimax programming problems in which the constraint mapping is nearly convex and the objective functions are proper nearly convex. First, under a relative interior-type qualification condition, we establish an exact subdifferential formula for the maximum function of finitely many nearly convex functions. Based on this calculus result, we derive necessary and sufficient optimality conditions for global optimal solutions of the considered minimax programming problems. We then study the sensitivity of the optimal value function and obtain explicit formulas for both its subdifferential and singular subdifferential. These formulas provide a complete first-order characterization of the generalized differential behavior of the optimal value function under perturbations of the parameter. The obtained results provide refined versions of the corresponding results established by An, Son, and Ngoan [Optimality conditions and sensitivity analysis in parametric nearly convex minimax programming. Optim. Lett. (2026). doi: 10.1007/s11590-026-02330-9].

***Keywords:*** Minimax programming; Relative interior; Near convexity; Optimality conditions; Optimal value function

## 1. Introduction

Optimization problems involving minimax objectives arise naturally in many areas of applied mathematics, engineering, economics, game theory, machine learning, and robust optimization. Such models provide an effective framework for describing decision-making problems under uncertainty, worst-case optimization, and multiobjective optimization through scalarization techniques. Classical monographs by Demyanov and Malozemov [1], Fiacco [2], Bonnans and Shapiro [3], and Ioffe and Tikhomirov [4] present systematic developments of minimax optimization and perturbation analysis, while more recent works have demonstrated numerous applications of minimax programming to robust

[*] Corresponding author, E-mail: nguyenvantuyen83@hpu2.edu.vn

and multiobjective optimization; see, for example, [5-7].

Sensitivity analysis, also known as differential stability analysis, investigates how optimal values and optimal solutions change under perturbations of parameters. This topic has become one of the central themes in variational analysis and optimization. Fundamental contributions were made by Auslender [8], Gauvin and Dubeau [9], Jourani [10], Ioffe and Penot [11], Mordukhovich, Nam and Yen [12], and many others. In the convex setting, several exact formulas for subdifferentials of optimal value functions have been established under various qualification conditions; see [13-16]. These results play an important role in optimality conditions, stability analysis, and numerical algorithms.

Parametric minimax programming combines the challenges of marginal function analysis and nonsmooth optimization. One of the earliest studies on the differential properties of the optimal value function for finite-dimensional parametric minimax problems goes back to Darkhovskii and Levitin [17]. More recently, Chuong and Kim [18] established optimality conditions for nonsmooth minimax programming problems, while An, Ngoan, and Tuyen [19] derived necessary and sufficient optimality conditions together with precise subdifferential formulas for the optimal value function of parametric convex minimax programming problems. Nevertheless, these studies essentially rely on convexity assumptions.

During the past decade, nearly convex analysis has emerged as an active research direction, providing a natural extension of classical convex analysis while preserving many of its fundamental properties. Nearly convex sets were systematically investigated by Moffat, Moursi, and Wang [20], and generalized differential calculus for nearly convex functions has recently been developed in [21, 22]. These developments have made it possible to extend several fundamental results of convex optimization to a substantially broader framework. In particular, Tuyen et al. [23] established approximate optimality conditions and sensitivity results for nearly convex optimization problems. However, despite these advances, the literature on nearly convex optimization has focused almost exclusively on optimization problems with a single objective function.

Very recently, An, Son, and Ngoan [24] initiated the study of optimality conditions and sensitivity analysis for parametric nearly convex minimax programming. Under suitable qualification conditions, they established optimality conditions together with subdifferential formulas for the associated optimal value function. Nevertheless, the qualification conditions required in [24] are relatively restrictive and limit the applicability of their results. It is therefore natural to ask whether these results can be refined under weaker qualification conditions while preserving the same conclusions.

The main difficulty lies in the simultaneous presence of the nonsmooth maximum operator and the weaker geometric structure of nearly convex functions and multifunctions, for which many classical calculus rules from convex analysis are no longer directly applicable. Motivated by this issue, the present paper develops a refined subdifferential calculus for maximum functions of nearly convex functions under weaker relative interior-type qualification conditions. These calculus results enable us to establish necessary and sufficient optimality conditions as well as exact formulas for the subdifferential and singular subdifferential of the optimal value function. Consequently, the corresponding results in [24] are significantly improved.

The rest of the paper is organized as follows. Section 2 recalls preliminary results on nearly convex analysis and establishes subdifferential calculus for the finite maximum of nearly convex functions. Section 3 derives necessary and sufficient optimality conditions for parametric nearly convex minimax programming. Section 4 is devoted to sensitivity analysis, where exact formulas for the subdifferential and singular subdifferential of the optimal value function are obtained. Some concluding remarks are given in Section 5.

## 2. Preliminaries

Throughout this work we deal with the Euclidean space $\mathbb{R}^n$ equipped with the usual scalar product $\langle \cdot, \cdot \rangle$ and the corresponding norm $\| \cdot \|$ We use the notation $B(x; \delta)$ to represent the open ball centered at $x \in \mathbb{R}^n$ with a radius of $\delta > 0.$ For a nonempty set $\Omega \subset \mathbb{R}^n,$ the interior, the relative closure, the affine hull, and the convex hull of $\Omega$ are denoted, respectively, by $\text{int}\Omega$, $\text{cl}\Omega$, $\text{aff}\,\Omega$, and $\text{co}\Omega.$

In this paper, we consider a *parametric discrete minimax programming problem* of the form

$$\min_{y \in G(x)} \max_{i \in I} \varphi_i(x, y), \tag{$P_x$}$$

Depending on the parameter $x$, where $G: \mathbb{R}^n \rightrightarrows \mathbb{R}^p$ is a given multifunction, $I := \{1, \ldots, m\}$, $\varphi_i : \mathbb{R}^n \times \mathbb{R}^p \to \overline{\mathbb{R}} := \mathbb{R} \cup \{-\infty, +\infty\}$, $i \in I$, are proper extended-real-valued functions.

Hereafter we denote

$$\varphi(x, y) := \max_{i \in I} \varphi_i(x, y)$$

for all $(x, y) \in \mathbb{R}^n \times \mathbb{R}^p$. Then the optimal value function $\mu : \mathbb{R}^n \to \overline{\mathbb{R}}$ of $(P_x)$ is

$$\mu(x) = \inf_{y \in G(x)} \varphi(x, y), \tag{1}$$

whereby convention, $\mu(x)$ is defined to be $+\infty$ if $x \notin \text{dom}\, G$. We define the solution map $M: \text{dom}\, G \rightrightarrows \mathbb{R}^p$ of $(P_x)$ by

$$M(x) := \{y \in G(x) \mid \mu(x) = \varphi(x, y)\}.$$

**Definition 2.1.** For a given parametric $x,$ a point $\overline{y} \in G(x)$ is said to be a *global optimal solution* of problem $(P_x)$, i.e., $\overline{y} \in M(x)$, if

$$\varphi(x, \overline{y}) \leq \varphi(x, y) \ \ \forall y \in G(x).$$

The aim of the present paper is to study optimality conditions and sensitivity analysis of parametric discrete minimax programming problem $(P_x)$ under nearly convexity. To do that, we need to recall some concepts of generalized differentiation for nearly convex functions.

Let us first recall that the *relative interior* of an arbitrary set $\Omega$ in $\mathbb{R}^n$ is defined by

$$\text{ri}\, \Omega := \{x \in \Omega \mid \text{there exists } \delta > 0 \text{ such that } B(x; \delta) \cap \text{aff}\, \Omega \subset \Omega\}.$$

**Definition 2.2.** A subset $\Omega$ of $\mathbb{R}^n$ is said to be *nearly convex* if there exists a convex set $C$ in $\mathbb{R}^n$ such that $C \subset \Omega \subset \text{cl}\, C.$

Clearly, every convex set is nearly convex, and every nearly convex subset of $\mathbb{R}$ is convex. However, when $n \geq 2$, there exist many nearly convex subsets of $\mathbb{R}^n$ that are not convex; see, for example, [20].

**Definition 2.3** (see [22])**.** Let $\Omega$ be a nonempty nearly convex subset of $\mathbb{R}^n$ and $\overline{x} \in \Omega$. The *normal cone* to $\Omega$ at $\overline{x}$ is given by

$$N(\overline{x}; \Omega) := \{x^* \in \mathbb{R}^n \mid \langle x^*, x - \overline{x} \rangle \leq 0, \forall x \in \Omega\}.$$

If $\overline{x} \notin \Omega,$ one puts $N(\overline{x}; \Omega) := \varnothing.$

By the definition, it is easy to see that $N(\overline{x};\Omega)$ is always closed and convex.

Let $f:\mathbb{R}^n \to \overline{\mathbb{R}}$ be a nearly convex function, we recall that the *domain* and *epigraph* of $f$ are given, respectively, by

$$\operatorname{dom} f := \{x \in \mathbb{R}^n \mid f(x) < +\infty\}$$

and

$$\operatorname{epi} f := \{(x,\alpha) \in \mathbb{R}^n \times \mathbb{R} \mid f(x) \leq \alpha\}.$$

We say that $f$ is *proper* if $\operatorname{dom} f$ is nonempty and $f(x) > -\infty$ for all $x \in \mathbb{R}^n$.

If $\operatorname{epi} f$ is a convex (resp., nearly convex) subset of $\mathbb{R}^n \times \mathbb{R}$, then $f$ is called a *convex* (resp., *nearly convex*) function. Since every convex function is continuous on $\operatorname{ri}(\operatorname{dom} f)$, the distinction between convexity and nearly convexity can occur only at the boundary of the domain.

Let $G:\mathbb{R}^n \rightrightarrows \mathbb{R}^p$ be a set-valued mapping. The *domain* and the *graph* of $G$ are defined, respectively, by

$$\operatorname{dom} G := \{x \in \mathbb{R}^n \mid G(x) \neq \varnothing\}$$

and

$$\operatorname{gph} G := \{(x,y) \in \mathbb{R}^n \times \mathbb{R}^p \mid y \in G(x)\}.$$

The set-valued mapping $G$ is called *proper* if $\operatorname{dom} G \neq \varnothing$. We say that $G$ is *convex* (resp., *nearly convex*) if its graph is a convex set (resp., nearly convex set) in $\mathbb{R}^n \times \mathbb{R}^p$.

**Definition 2.4** (see [22])**.** Let $f:\mathbb{R}^n \to \overline{\mathbb{R}}$ be a proper and nearly convex function with $\overline{x} \in \operatorname{dom} f$. The *subdifferential* of $f$ at $\overline{x}$ is given by

$$\partial f(\overline{x}) := \{x^* \in \mathbb{R}^n \mid \langle x^*, x - \overline{x} \rangle \leq f(x) - f(\overline{x}), \forall x \in \mathbb{R}^n\},$$

while the *singular* or *horizon subdifferential* of $f$ at $\overline{x}$ is the set

$$\partial^\infty f(\overline{x}) := \{x^* \in \mathbb{R}^n \mid (x^*,0) \in N((\overline{x}, f(\overline{x})); \operatorname{epi} f)\}.$$

We put $\partial f(\overline{x}) := \partial^\infty f(\overline{x}) := \varnothing$ whenever $\overline{x} \notin \operatorname{dom} f$.

By [22, Proposition 5.4(e)], one has $x^* \in \partial f(\overline{x}) \Leftrightarrow (x^*,-1) \in N((\overline{x}, f(\overline{x})); \operatorname{epi} f)$.

Consider the indicator function $\delta_\Omega:\mathbb{R}^n \to \mathbb{R} \cup \{+\infty\}$ defined by

$$\delta_\Omega(x) = \begin{cases} 0, & \text{if } x \in \Omega, \\ +\infty, & \text{otherwise.} \end{cases}$$

By the definition of normal cone and subdifferentials, it is clear that

$$N(x;\Omega) = \partial \delta_\Omega(x) = \partial^\infty \delta_\Omega(x), \forall x \in \Omega.$$

**Proposition 2.5**. *If* $f:\mathbb{R}^n \to \overline{\mathbb{R}}$ *is nearly convex, then*

$$\partial^\infty f(x) = N(x; \operatorname{dom} f) \ \ \forall x \in \mathbb{R}^n.$$

*Consequently, for any* $x \in \operatorname{dom} f$*,* $\partial^\infty f(x)$ *is a closed convex cone.*

*Proof.* The proof is based on the idea of An and Yen in [14, Proposition 4.2]. Since $f$ is nearly convex, $\operatorname{epi} f$ is a nearly convex subset in $\mathbb{R}^n \times \mathbb{R}$. Thus

$$
\begin{aligned}
x^* \in \partial^\infty f(x) &\Leftrightarrow (x^*, 0) \in N((x, f(x)); \operatorname{epi} f) \\
&\Leftrightarrow \langle (x^*, 0), (y, \mu) - (x, f(x)) \rangle \le 0 \ \ \forall (y, \mu) \in \operatorname{epi} f \\
&\Leftrightarrow \langle x^*, y - x \rangle \le 0 \ \ \forall y \in \operatorname{dom} f \\
&\Leftrightarrow x^* \in N(x; \operatorname{dom} f).
\end{aligned}
$$

This implies that $\partial^\infty f(x) = N(x; \operatorname{dom} f)$, and hence, for any $x \in \operatorname{dom} f$, $\partial^\infty f(x)$ is a closed convex cone since this property holds for $N(x; \operatorname{dom} f)$. □

**Proposition 2.6** (see [23, Proposition 2]). *Let $f : \mathbb{R}^n \to \overline{\mathbb{R}}$ be a proper and nearly convex function. Then, for any $\overline{x} \in \mathbb{R}^n$, $\partial f(\overline{x})$ is always a closed and convex set. If, in addition, $\overline{x} \in \operatorname{ri}(\operatorname{dom} f)$, then $\partial f(\overline{x})$ is nonempty.*

**Proposition 2.7** (see [22, Corollary 5.5]). *Let $f_i : \mathbb{R}^n \to \overline{\mathbb{R}}$, $i = 1, \ldots, m$, be proper nearly convex functions. If*

$$
\bigcap_{i=1}^{m} \operatorname{ri}(\operatorname{dom} f_i) \ne \varnothing,
$$

*then $f_1 + \ldots + f_m$ is nearly convex and we have the equality*

$$
\partial (f_1 + \ldots + f_m)(x) = \partial f_1(x) + \ldots + \partial f_m(x) \ \ \forall x \in \bigcap_{i=1}^{m} \operatorname{dom} f_i.
$$

We now present intersection rules for normal cones.

**Theorem 2.8** (cf. [22, Theorem 5.1]). *Let $C_i$, $i = 1, \ldots, m$, be nearly convex sets in $\mathbb{R}^n$ such that*

$$
\bigcap_{i=1}^{m} \operatorname{ri} C_i \ne \varnothing.
$$

*Then for each $\overline{x} \in C := \bigcap\limits_{i=1}^{m} C_i$, one has*

$$
N(\overline{x}; C) = N(\overline{x}; C_1) + \ldots + N(\overline{x}; C_n).
$$

*Proof.* The proof follows directly from [22, Theorem 5.1] by induction. □

Next, we present a consequence of the normal cone intersection rule of Theorem 2.8 to calculate subgradients of maxima of finitely many nearly convex functions. Consider the maximum function.

$$
f(x) := \max\{ f_i(x) \mid i = 1, \ldots, m \}, \ x \in \mathbb{R}^n
$$

defined on $\mathbb{R}^n$, where all functions $f_i : \mathbb{R}^n \to \overline{\mathbb{R}}$ are *nearly convex*. Denote

$$
I(\overline{x}) := \{ i = 1, \ldots, m \mid f_i(\overline{x}) = f(\overline{x}) \}
$$

the active index set at $\overline{x} = \bigcap\limits_{i=1}^{m} \operatorname{dom} f_i$, and

$$\Lambda(\overline{x}) := \left\{ (\lambda_1, \ldots, \lambda_m) \in \mathbb{R}_+^m \mid \sum_{i=1}^{m} \lambda_i = 1, \lambda_i [f_i(\overline{x}) - f(\overline{x})] = 0, i = 1, \ldots, m \right\}.$$

By [22, Corollary 4.10], the maximum function $f$ is nearly convex provided that the following qualification condition is satisfied:

$$\bigcap_{i=1}^{m} \mathrm{ri}(\mathrm{dom} f_i) \neq \varnothing. \tag{2}$$

The following proposition provides subdifferential formulas for maximum functions and plays a central role in our investigation.

**Theorem 2.9**. *For any* $\overline{x} \in \bigcap_{i=1}^{m} \mathrm{dom}\, f_i$, *the following inclusion always holds*

$$\partial f(\overline{x}) \supset \bigcup \left\{ \sum_{i \in I(\overline{x})} \lambda_i \circ \partial f_i(\overline{x}), (\lambda_1, \ldots, \lambda_m) \in \Lambda(\overline{x}) \right\}, \tag{3}$$

*where* $\lambda_i \circ \partial f_i(\overline{x})$ *is defined as* $\lambda_i \partial f_i(\overline{x})$ *when* $\lambda_i > 0$ *and as* $\partial^\infty f_i(\overline{x})$ *when* $\lambda_i = 0$.

*If, in addition, the qualification condition* (2) *holds and* $f_i$, $i \notin I(\overline{x})$, *are upper semicontinuous* (*usc henceforth*) *at* $\overline{x}$, *then one has*

$$\partial f(\overline{x}) = \bigcup \left\{ \sum_{i \in I(\overline{x})} \lambda_i \circ \partial f_i(\overline{x}), (\lambda_1, \ldots, \lambda_m) \in \Lambda(\overline{x}) \right\}, \tag{4}$$

*and*

$$\partial^\infty f(\overline{x}) = \sum_{i \in I(\overline{x})} \partial^\infty f_i(\overline{x}). \tag{5}$$

*Proof.* Fix $\overline{x} \in \bigcap_{i=1}^{m} \mathrm{dom}\, f_i$. We first claim that $\partial f_i(\overline{x}) \subset \partial f(\overline{x})$ and $\partial^\infty f_i(\overline{x}) \subset \partial^\infty f(\overline{x})$ for any $i \in I(\overline{x})$. Indeed, assume that $i \in I(\overline{x})$ and $x^* \in \partial f_i(\overline{x})$. Then, by the definition of the subdifferential, one has

$$\begin{aligned} \langle x^*, x - \overline{x} \rangle &\leq f_i(x) - f_i(\overline{x}) \\ &= f_i(x) - f(\overline{x}) \leq f(x) - f(\overline{x}) \quad \forall x \in \mathbb{R}^n. \end{aligned}$$

This implies that $x^* \in \partial f(\overline{x})$ and so $\partial f_i(\overline{x}) \subset \partial f(\overline{x})$. Now, let any $x^* \in \partial^\infty f_i(\overline{x})$. Then, by Proposition 2.5, one has $x^* \in N(\overline{x}; \mathrm{dom} f)$. Clearly, $\mathrm{dom}\, f \subset \mathrm{dom}\, f_i$ and so

$$N(\overline{x}; \mathrm{dom}\, f_i) \subset N(\overline{x}; \mathrm{dom}\, f).$$

This implies that $x^* \in N(\overline{x}; \mathrm{dom}\, f)$ and hence $x^* \in \partial^\infty f(\overline{x})$, as required.

Proof of (3): Let any $x^*$ belong to the right-hand side of (3). Then, there exist $(\lambda_1, \ldots, \lambda_m) \in \Lambda(\overline{x})$, $x_i^* \in \partial f_i(\overline{x})$ for $i \in I(\overline{x})$ with $\lambda_i > 0$, and $x_j^* \in \partial^\infty f_j(\overline{x})$ for $j \in I(\overline{x})$ with $\lambda_j = 0$ such that

$$x^* = \sum_{\substack{i \in I(\overline{x}), \\ \lambda_i > 0}} \lambda_i x_i^* + \sum_{\substack{j \in I(\overline{x}), \\ \lambda_j = 0}} x_j^*.$$

Clearly, $\sum_{\substack{i\in I(\overline{x}),\\ \lambda_i>0}} \lambda_i = 1$. By the convexity of $\partial f(\overline{x})$ (see Proposition 2.6) and the fact that $\partial f_i(\overline{x}) \subset \partial f(\overline{x})$ for $i \in I(\overline{x})$, one has

$$\sum_{\substack{i\in I(\overline{x}),\\ \lambda_i>0}} \lambda_i x_i^* \in \partial f(\overline{x}).$$

Since $\partial^\infty f(\overline{x})$ is a convex cone and $\partial^\infty f_j(\overline{x}) \subset \partial^\infty f(\overline{x})$ for all $j \in I(\overline{x})$, we obtain that

$$\sum_{\substack{j\in I(\overline{x}),\\ \lambda_j=0}} x_j^* \subset \partial^\infty f(\overline{x}).$$

Furthermore, by the definition of subdifferentials, it is easy to check that $\partial f(\overline{x}) + \partial^\infty f(\overline{x}) \subset \partial f(\overline{x}).$ Thus

$$x^* = \sum_{\substack{i\in I(\overline{x}),\\ \lambda_i>0}} \lambda_i x_i^* + \sum_{\substack{j\in I(\overline{x}),\\ \lambda_j=0}} x_j^* \in \partial f(\overline{x})$$

and so (3) holds.

To prove (4), it suffices to show that the reverse inclusion in (3) also holds. By the definition of $f$, it is clear that

$$\text{epi } f = \bigcap_{i=1}^m \text{epi } f_i.$$

If the qualification condition (2) holds, then, there exists $x_0 \in \cap_{i=1}^m \text{ ri}(\text{dom } f_i).$ By [22, Proposition 3.7], one has $(x_0, f(x_0)+1) \in \cap_{i=1}^m \text{ ri}(\text{epi } f_i)$. Hence,

$$\bigcap_{i=1}^m \text{ ri}(\text{epi } f_i) \neq \varnothing.$$

This and Theorem 2.8 imply that

$$N((\overline{x}, f(\overline{x})); \text{epi } f) = \sum_{i=1}^m N((\overline{x}, f(\overline{x})); \text{epi } f_i).$$

For each $i \notin I(\overline{x})$, one has $f_i(\overline{x}) < f(\overline{x})$ and by the upper semicontinuity of $f_i$ at $\overline{x}$ and [24, Lemma 2.3], $N((\overline{x}, f(\overline{x})); \text{epi } f_i) = \{0\}$. This implies that

$$N((\overline{x}, f(\overline{x})); \text{epi } f) = \sum_{i\in I(\overline{x})} N((\overline{x}, f(\overline{x})); \text{epi } f_i).$$

Now let any $x^* \in \partial f(\overline{x})$. Then, by [22, Proposition 5.4(e)], one has

$$(x^*, -1) \in N((\overline{x}, f(\overline{x})); \text{epi } f) = \sum_{i\in I(\overline{x})} N((\overline{x}, f(\overline{x})); \text{epi } f_i).$$

Hence, there exist $(x_i^*, -\lambda_i) \in N((\overline{x}, f(\overline{x})); \text{epi } f_i), i \in I(\overline{x})$, such that

$$(x^*, -1) = \sum_{i\in I(\overline{x})} (x_i^*, -\lambda_i).$$

This implies that $x^* = \sum_{i \in I(\overline{x})} x_i^*$ and $\sum_{i \in I(\overline{x})} \lambda_i = 1$. Noting that $f_i(\overline{x}) = f(\overline{x})$ whenever $i \in I(\overline{x})$, since $(x_i^*, -\lambda_i) \in N((\overline{x}, f(\overline{x})); \text{epi } f_i),\ i \in I(\overline{x})$, one has

$$\langle x_i^*, x - \overline{x} \rangle - \lambda_i(\mu - f_i(\overline{x})) \leq 0 \ \ \forall (x, \mu) \in \text{epi } f_i.$$

Clearly, $(\overline{x}, f_i(\overline{x}) + \alpha) \in \text{epi} f_i$ for all $\alpha > 0$. It follows that $-\lambda_i \alpha \leq 0$ for all $\alpha > 0$. Hence, $\lambda_i \geq 0$ for all $i \in I(\overline{x})$.

Fix $i \in I(\overline{x})$. If $\lambda_i > 0$, then, by [22, Proposition 5.4(e)], $x_i^* \in \lambda_i \partial f_i(\overline{x})$. If $\lambda_i = 0$, then $(x_i^*, 0) \in N((\overline{x}, f(\overline{x})); \text{epi } f_i)$ and which yields $x_i^* \in \partial^\infty f_i(\overline{x})$. This and the fact that $x^* = \sum_{i \in I(\overline{x})} x_i^*$ imply that $x^*$ belongs to the right-hand side of (4). Thus

$$\partial f(\overline{x}) \subset \bigcup \left\{ \sum_{i \in I(\overline{x})} \lambda_i \circ \partial f_i(\overline{x}), (\lambda_1, \ldots, \lambda_m) \in \Lambda(\overline{x}) \right\}.$$

This, together with (3), implies that (4) holds.

Proof of (5): Let any $x^* \in \sum_{i \in I(\overline{x})} \partial^\infty f_i(\overline{x})$. Then, there exist $x_i^* \in \partial^\infty f_i(\overline{x}), i \in I(\overline{x})$ such that $x^* = \sum_{i \in I(\overline{x})} x_i^*$. Noting that $\partial^\infty f_i(\overline{x}) \subset \partial^\infty f(\overline{x})$ for all $i \in I(\overline{x})$. Since $\partial^\infty f(\overline{x})$ is a convex cone, $x^* = \sum_{i \in I(\overline{x})} x_i^* \in \partial^\infty f(\overline{x})$. Thus $\sum_{i \in I(\overline{x})} \partial^\infty f_i(\overline{x}) \subset \partial^\infty f(\overline{x})$. Conversely, take any $x^* \in \partial^\infty f(\overline{x})$. This means that

$$(x^*, 0) \in N((\overline{x}, f(\overline{x})); \text{epi } f) = \sum_{i \in I(\overline{x})} N((\overline{x}, f(\overline{x})); \text{epi } f_i).$$

Thus, there exist $(x_i^*, -\lambda_i) \in N((\overline{x}, f(\overline{x})); \text{epi } f_i)$, $i \in I(\overline{x})$ such that

$$(x^*, 0) = \sum_{i \in I(\overline{x})} (x_i^*, \lambda_i). \tag{6}$$

Using similar arguments applied in the proof of (4) we have $\lambda_i \geq 0$ for all $i \in I(\overline{x})$. This implies that $\lambda_i = 0$ and so $x_i^* \in \partial^\infty f_i(\overline{x})$ for all $i \in I(\overline{x})$. Thus,

$$x^* = \sum_{i \in I(\overline{x})} x_i^* \in \sum_{i \in I(\overline{x})} \partial^\infty f_i(\overline{x})$$

and so (5) holds. The proof is completed. □

**Remark 2.10**. In [24, Theorem 3.1], the authors derived subdifferential formulas of the maximum function at a point $\overline{x}$ under the qualification condition $\overline{x} \in \cap_{i=1}^m \text{ri}(\text{dom } f_i)$. This assumption is quite restrictive, as it requires the reference point itself to belong to the intersection of the relative interiors of the domains. In contrast, our result only assumes the much weaker condition

$$\bigcap_{i=1}^m \text{ri}(\text{dom } f_i) \neq \varnothing.$$

In fact, all the other assumptions in our result are the same as those in [24, Theorem 3.1]; the only difference is that our qualification condition is strictly weaker, since it does not require the reference point $\bar{x}$ to belong to the above intersection. Thus, our subdifferential formulas apply under a qualification condition that is independent of the point at which the subdifferentials are computed. Moreover, our proof is based on a normal-cone intersection formula, whereas the proof in [24] relies on a coderivative formula for the intersection mapping.

Under the regularity condition based on the continuity of all functions $f_i$ at $\bar{x}$, one can obtain the following subdifferential maximum rules.

**Corollary 2.11** (cf. [24, Corollary 3.1]). *If all the functions $f_i$, $i \in I$, are continuous at $\bar{x} \in \mathbb{R}^n$, then we have*

$$\partial f(\bar{x}) = \mathrm{co}\left( \bigcup_{i \in I(\bar{x})} \partial f_i(\bar{x}) \right)$$

*and*

$$\partial^\infty f(\bar{x}) = \sum_{i \in I(\bar{x})} \partial^\infty f_i(\bar{x}).$$

*Proof.* Since the functions $f_i$, $i \in I$, are continuous at $\bar{x}$, it is easy to see that

$$(\bar{x}, f_i(\bar{x}) + 1) \in \mathrm{int}(\mathrm{epi}\, f_i) = \mathrm{ri}(\mathrm{epi}\, f_i).$$

Hence, by [22, Proposition 3.7], $\bar{x} \in \mathrm{ri}(\mathrm{dom} f_i)$ for all $i \in I$. This implies that the qualification condition (2) is satisfied and the conclusions follow directly from Theorem 2.9. □

## 3. Optimality conditions

In this section, we consider nearly convex minimax programming problems, a special convex optimization problem, in which the objective function is given by finitely many nearly convex functions.

The next theorem describes some necessary and sufficient optimality conditions for $\left(P_x\right)$ at a given parameter $\bar{x} \in \mathbb{R}^n$.

**Theorem 3.1** (Necessary and sufficient optimality condition of type I). *Let $\bar{x} \in \mathbb{R}^n$ and let $\bar{y} \in \cap_{i \in I} \mathrm{dom} \varphi_i(\bar{x}, \cdot)$. Assume that $\varphi_i(\bar{x}, \cdot)$, $i \in I$, are nearly convex functions, and $G(\bar{x})$ is a nearly convex set. If*

$$\bigcap_{i \in I} \mathrm{ri}(\mathrm{dom} \varphi_i(\bar{x}, \cdot)) \cap \mathrm{ri} G(\bar{x}) \neq \varnothing \tag{7}$$

*and $\varphi_i(\bar{x}, \cdot)$, $i \notin I(\bar{x}, \bar{y}) := \{i \in I \mid \varphi_i(\bar{x}, \bar{y}) = \varphi(\bar{x}, \bar{y})\}$, are usc at $\bar{y}$, then, $\bar{y}$ is a global solution of problem $(P_{\bar{x}})$ if and only if*

$$0 \in \bigcup \left\{ \sum_{i \in I(\bar{x}, \bar{y})} \lambda_i \circ \partial_y \varphi_i(\bar{x}, \bar{y}), (\lambda_1, \ldots, \lambda_m) \in \Lambda(\bar{x}, \bar{y}) \right\} + N(\bar{y}; G(\bar{x})), \tag{8}$$

*where*

$$\Lambda(\bar{x}, \bar{y}) := \left\{ (\lambda_1, \ldots, \lambda_m) \in \mathbb{R}_+^m \mid \sum_{i \in I} \lambda_i = 1, \lambda_i [\varphi_i(\bar{x}, \bar{y}) - \varphi(\bar{x}, \bar{y})] = 0, i \in I \right\}.$$

*Proof.* Consider the function $\psi(\cdot) := \varphi(\bar{x}, \cdot) + \delta_{G(\bar{x})}(\cdot)$. Then, $\bar{y}$ is a global solution of problem $(P_{\bar{x}})$, i.e., $\bar{y} \in M(\bar{x})$, if and only if $\bar{y}$ is a global minimizer of $\psi$ on $\mathbb{R}^n$. By the definition of the subdifferential, this is equivalent to the fact that

$$0 \in \partial \psi(\overline{y}) = \partial \Big( \varphi(\overline{x}, \cdot) + \delta_{G(\overline{x})}(\cdot) \Big)(\overline{y}),$$

It follows from (7) and Proposition 2.7 that

$$0 \in \partial_y \varphi(\overline{x}, \overline{y}) + N(\overline{y}; G(\overline{x})). \tag{9}$$

Furthermore, by (7), one has $\cap_{i \in I} \operatorname{ri}(\operatorname{dom} \varphi_i(\overline{x}, \cdot)) \neq \varnothing$. Hence, it follows from Theorem 2.9 that

$$\partial_y \varphi(\overline{x}, \overline{y}) = \bigcup \Big\{ \sum_{i \in I(\overline{x}, \overline{y})} \lambda_i \circ \partial_y \varphi_i(\overline{x}, \overline{y}), (\lambda_1, \ldots, \lambda_m) \in \Lambda(\overline{x}, \overline{y}) \Big\}. \tag{10}$$

Combining (9) and (10) we obtain (8), which completes the proof. □

**Remark 3.2.** Our result Theorem 3.1 improves the corresponding result in [24, Theorem 3.2] by removing the assumption that

$$\overline{y} \in \bigcap_{i \in I} \operatorname{ri}(\operatorname{dom} \varphi_i(\overline{x}, \cdot)),$$

namely, assumption (i) in [24, Theorem 3.2].

By involving Theorem 2.11 we obtain the necessary and sufficient optimality conditions for $(P_x)$ at a given parameter $\overline{x} \in \mathbb{R}^n$.

**Theorem 3.3** (Necessary and sufficient optimality condition of type II). *Let* $\overline{x} \in \mathbb{R}^n$ *and let* $\overline{y} \in \cap_{i \in I} \operatorname{dom} \varphi_i(\overline{x}, \cdot)$. *Assume that* $\varphi_i(\overline{x}, \cdot)$, $i \in I$, *are nearly convex functions and* $G(\overline{x})$ *is a nearly convex set. If all functions* $\varphi_i(\overline{x}, \cdot), i \in I,$ *are continuous at* $\overline{y}$, *and* $\overline{y} \in \operatorname{ri} G(\overline{x})$, *then,* $\overline{y}$ *is a global solution of problem* $(P_{\overline{x}})$ *if and only if*

$$0 \in \bigcup \Big\{ \sum_{i \in I(\overline{x}, \overline{y})} \lambda_i \partial_y \varphi_i(\overline{x}, \overline{y}), (\lambda_1, \ldots, \lambda_m) \in \Lambda(\overline{x}, \overline{y}) \Big\} + N(\overline{y}; G(\overline{x})).$$

*Proof.* The proof is similar to that of Theorem 3.1. By using similar arguments as in the proof of Theorem 3.1, we see that $\overline{y}$ is a global solution of problem $(P_{\overline{x}})$ if and only if

$$0 \in \partial \psi(\overline{y}) = \partial \Big( \varphi(\overline{x}, \cdot) + \delta_{G(\overline{x})}(\cdot) \Big)(\overline{y}).$$

For each $i \in I$, since the function $\varphi_i(\overline{x}, \cdot)$ is continuous at $\overline{y}$, one has

$$(\overline{y}, \varphi_i(\overline{x}, \overline{y}) + 1) \in \operatorname{int}(\operatorname{epi} \varphi_i(\overline{x}, \cdot)) = \operatorname{ri}(\operatorname{epi} \varphi_i(\overline{x}, \cdot)).$$

By [22, Proposition 3.7], one has $\overline{y} \in \operatorname{ri}(\operatorname{dom} \varphi_i(\overline{x}, \cdot))$ for all $i \in I$. This and the fact that $\overline{y} \in \operatorname{ri} G(\overline{x})$ imply that

$$\overline{y} \in \operatorname{ri}(\operatorname{dom} \varphi(\overline{x}, \cdot)) \cap \operatorname{ri}(\operatorname{dom} \delta_{G(\overline{x})}(\cdot)) = \bigcap_{i \in I} \operatorname{ri}(\operatorname{dom} \varphi_i(\overline{x}, \cdot)) \cap \operatorname{ri} G(\overline{x}).$$

Thus, by Proposition 2.7, one has

$$0 \in \partial_y \varphi(\overline{x}, \overline{y}) + N(\overline{y}; G(\overline{x})). \tag{11}$$

Moreover, from Theorem 2.11 we get the representation of the first term in the right-hand side of (11) as

$$\partial_y \varphi(\overline{x}, \overline{y}) = \operatorname{co} \Big( \bigcup_{i \in I(\overline{x}, \overline{y})} \partial_y \varphi_i(\overline{x}, \overline{y}) \Big) = \bigcup \Big\{ \sum_{i \in I(\overline{x}, \overline{y})} \lambda_i \partial_y \varphi_i(\overline{x}, \overline{y}), (\lambda_1, \ldots, \lambda_m) \in \Lambda(\overline{x}, \overline{y}) \Big\},$$

which completes the proof of the theorem. □

**Remark 3.4.** The proof of Theorem 3.3 relies on (11), which is valid only under the condition

$$\overline{y} \in \bigcap_{i \in I} \mathrm{ri}(\mathrm{dom}\varphi_i(\overline{x}, \cdot)) \cap \mathrm{ri}G(\overline{x}).$$

Hence, the assumption $\overline{y} \in \mathrm{ri}\, G(\overline{x})$ is indispensable. Since this assumption is not included among the hypotheses of [24, Corollary 3.2], the proof cannot be justified as presented. Consequently, [24, Corollary 3.2], appears to require the additional assumption $\overline{y} \in \mathrm{ri}\, G(\overline{x})$.

## 4. Sensitivity Analysis

In this section we aim at estimating/computing the subdifferential and singular subdifferential of the optimal value function $\mu$ given by (1) via corresponding normal cones of $\mathrm{gph}G$ and subdifferentials of $\varphi_i$.

**Proposition 4.1.** *Let* $\varphi_i : \mathbb{R}^n \times \mathbb{R}^p \to \overline{\mathbb{R}}$, $i \in I$, *be proper nearly convex functions, and let* $G : \mathbb{R}^n \rightrightarrows \mathbb{R}^p$ *nearly convex set-valued mapping. Assume that the following qualification condition holds*

$$\bigcap_{i \in I} \mathrm{ri}(\mathrm{dom}\varphi_i) \cap \mathrm{ri}(\mathrm{gph}G) \neq \varnothing. \tag{12}$$

*Then, the function* $\mu$ *defined by* (1) *is nearly convex.*

*Proof.* It follows from (12) that $\cap_{i \in I} \mathrm{ri}(\mathrm{dom}\varphi_i)$ is nonempty. Hence, by [22, Corollary 4.10], the function $\varphi(x, y) := \max_{i \in I} \varphi_i(x, y)$ is nearly convex. Clearly, $\mathrm{dom}\varphi = \cap_{i \in I} \mathrm{dom}\varphi_i$ and so

$$\mathrm{ri}(\mathrm{dom}\varphi) = \bigcap_{i \in I} \mathrm{ri}(\mathrm{dom}\varphi_i)$$

due to [22, Theorem 2.2]. Hence, (12) is equivalent to

$$\mathrm{ri}(\mathrm{dom}\varphi) \cap \mathrm{ri}(\mathrm{gph}G) \neq \varnothing.$$

This and [21, Theorem 5.2] imply that $\mu$ is nearly convex. $\square$

We are now in a position to establish formulas for computing the subdifferential and the singular subdifferential of $\mu$.

**Theorem 4.2.** *Suppose that the constraint mapping* $G$ *is nearly convex, the functions* $\varphi_i$, $i \in I$, *are nearly convex, and the optimal value function* $\mu(\cdot)$ *is finite at* $\overline{x} \in \mathrm{dom}M$. *Let* $\overline{y} \in M(\overline{x})$. *Suppose further that the qualification condition* (12) *holds and the functions* $\varphi_i$, $i \notin I(\overline{x}, \overline{y}) := \{i \in I \mid \varphi_i(\overline{x}, \overline{y}) = \varphi(\overline{x}, \overline{y})\}$, *are usc at* $(\overline{x}, \overline{y})$. *Then, we have:*

(i)

$$\partial\mu(\overline{x}) = \left\{ x^* \in \mathbb{R}^n \mid (x^*, 0) \in \bigcup \left\{ \sum_{i \in I(\overline{x}, \overline{y})} \lambda_i \circ \partial\varphi_i(\overline{x}, \overline{y}),\ (\lambda_1, \ldots, \lambda_m) \in \Lambda(\overline{x}, \overline{y}) \right\} + N((\overline{x}, \overline{y});\, \mathrm{gph}\, G) \right\}, \tag{13}$$

*where*

$$\Lambda(\overline{x}, \overline{y}) := \left\{ (\lambda_1, \ldots, \lambda_m) \in \mathbb{R}_+^m \mid \sum_{i \in I} \lambda_i = 1, \lambda_i[\varphi_i(\overline{x}, \overline{y}) - \varphi(\overline{x}, \overline{y})] = 0, i \in I \right\}.$$

(ii)

$$\partial^\infty \mu(\overline{x}) = \left\{ x^* \in \mathbb{R}^n \mid (x^*, 0) \in \sum_{i \in I(\overline{x}, \overline{y})} \partial^\infty \varphi_i(\overline{x}, \overline{y}) + N((\overline{x}, \overline{y}); \mathrm{gph}\, G) \right\}. \tag{14}$$

*Proof.* Let $\overline{x} \in \mathrm{dom} M$. This means that $M(\overline{x}) \neq \varnothing$. Take any $\overline{y} \in M(\overline{x})$. By Proposition 4.1, the function $\mu$ is nearly convex.

(i) By definition of the subdifferential, one has $x^* \in \partial\mu(\overline{x})$ if and only if for any $x \in \mathbb{R}^n$,

$$\begin{aligned} \langle x^*, x - \overline{x} \rangle &\leq \mu(x) - \mu(\overline{x}) = \mu(x) - \varphi(\overline{x}, \overline{y}) \\ &\leq \varphi(x, y) - \varphi(\overline{x}, \overline{y}) \text{ for all } y \in G(x), \end{aligned}$$

or, equivalently, the following inequality holds

$$\langle x^*, x - \overline{x} \rangle + \langle 0, y - \overline{y} \rangle \leq \varphi(x, y) + \delta_{\mathrm{gph}\, G}(x, y) - [\varphi(\overline{x}, \overline{y}) + \delta_{\mathrm{gph}\, G}(\overline{x}, \overline{y})] \ \ \forall (x, y) \in \mathbb{R}^n \times \mathbb{R}^p.$$

Denote $\psi(x, y) := \varphi(x, y) + \delta_{\mathrm{gph}\, G}(x, y)$, then the latter means that

$$(x^*, 0) \in \partial\psi(\overline{x}, \overline{y}) = \partial\left(\varphi + \delta_{\mathrm{gph}\, G}\right)(\overline{x}, \overline{y}).$$

By the qualification condition (12) and Proposition (2.7), we get

$$(x^*, 0) \in \partial\varphi(\overline{x}, \overline{y}) + N((\overline{x}, \overline{y}); \mathrm{gph} G). \tag{15}$$

Moreover, it follows from (12) that

$$\bigcap_{i \in I} \mathrm{ri}(\mathrm{dom}\, \varphi_i) \neq \varnothing.$$

Hence, by Theorem 2.9, one has

$$\partial\varphi(\overline{x}, \overline{y}) = \left\{ \sum_{i \in I(\overline{x}, \overline{y})} \lambda_i \circ \partial\varphi_i(\overline{x}, \overline{y}), (\lambda_1, \ldots, \lambda_m) \in \Lambda(\overline{x}, \overline{y}) \right\} \tag{16}$$

Therefore, (13) follows by combining (15) and (16).

(ii) We will use (15) to prove (14). We see that $x \in \mathrm{dom} \mu$ if and only if

$$\mu(x) = \min\{\varphi(x, y) \mid y \in G(x)\} < \infty.$$

Hence, $x \in \mathrm{dom} \mu$ if and only if there exists an $y \in G(x)$ such that $(x, y) \in \mathrm{dom} \varphi$. This implies that

$$\delta_{\mathrm{dom} \mu}(x) = \min\{\delta_{\mathrm{dom} \varphi}(x, y) \mid y \in G(x)\}.$$

By (12), one has

$$\mathrm{ri}(\mathrm{dom} \delta_{\mathrm{dom} \varphi}) \cap \mathrm{ri}(\delta_{\mathrm{gph} G}) = \mathrm{ri}(\mathrm{dom} \varphi) \cap \mathrm{ri}(\mathrm{gph} G) \neq \varnothing.$$

Thus, we can apply (15) to the case where $\delta_{\mathrm{dom} \mu}$ and $\delta_{\mathrm{dom} \varphi}$ play the respective roles of $\mu$ and $\varphi$. This means that $x^* \in \partial\delta_{\mathrm{dom} \mu}(\overline{x})$ if and only if

$$(x^*, 0) \in \partial\delta_{\mathrm{dom} \varphi}(\overline{x}, \overline{y}) + N((\overline{x}, \overline{y}); \mathrm{gph} G).$$

Noting that, by Proposition 2.5, $\partial\delta_{\mathrm{dom} \mu}(\overline{x}) = N(\overline{x}; \mathrm{dom} \mu) = \partial^\infty \mu(\overline{x})$ and

$$\partial\delta_{\mathrm{dom} \varphi}(\overline{x}, \overline{y}) = N((\overline{x}, \overline{y}); \mathrm{dom} \varphi) = \partial^\infty \varphi(\overline{x}, \overline{y}).$$

Furthermore, by (12) and the singular subdifferential sum rule in Theorem 2.9, we obtain

$$\partial^\infty \varphi(\overline{x}, \overline{y}) = \sum_{i \in I(\overline{x}, \overline{y})} \partial^\infty \varphi_i(\overline{x}, \overline{y}).$$

Thus, $x^* \in \partial^\infty \mu(\overline{x})$ if and only if

$$(x^*,0) \in \sum_{i\in I(\overline{x},\overline{y})} \partial^\infty \varphi_i(\overline{x},\overline{y}) + N((\overline{x},\overline{y});\ \text{gph } G),$$

which completes the proof of the theorem. □

**Remark 4.3.** As in Remark 3.2, Theorem 4.2 strengthens the corresponding result in [24, Theorem 3.3] by establishing the same conclusion without assumption (i) of that theorem.

The following example illustrates the applicability of our results.

Example 4.4. Let $n = p = 1$ and let $\varphi_1$, $\varphi_2$, and $G$ be as in [24, Example 3.1]. More precisely, $\varphi_1(x,y) = x + y$,

$$\varphi_2(x,y) = \begin{cases} |x| + \frac{3}{2}|y|, & \text{if } (x,y) \in [-1,1]\times[-1,1] \setminus \{(\frac{1}{2},1)\}, \\ +\infty, & \text{otherwise,} \end{cases}$$

and $G(x) = \{y \in \mathbb{R} \mid y \geq |x|\}$. Then, $\varphi_1$, $\varphi_2$ are nearly convex functions and $G$ is a nearly convex set-valued mapping. Notice that $\varphi_2$ is nonconvex. The optimal value function $\mu$ of (1) is $\mu(x) = \frac{5}{2}|x|$ for all $x \in [-1,1]$. Clearly, the qualification condition (12) is satisfied, and Theorem 4.2 can be applied for all $(\overline{x},\overline{y}) \in \text{gph } M$, for example, $(\overline{x},\overline{y}) = (1,1)$. Indeed, since $\varphi_2(x,y) \geq \varphi_1(x,y)$ for all $(x,y) \in \text{dom } \varphi_2$, we see that $\varphi(x,y) = \varphi_2(x,y)\ \forall (x,y) \in \text{dom } \varphi_2$ and so $I(\overline{x},\overline{y}) = \{2\}$. An easy computation shows that $\partial\varphi_2(\overline{x},\overline{y}) = \left\{\left(1, \frac{3}{2}\right)\right\}$ and $N((\overline{x},\overline{y}); \text{gph } G) = \{(t,-t) \mid t \geq 0\}$. Hence, it follows from (13) that

$$\partial\mu(\overline{x}) = \left\{x^* \mid (x^*,0) \in \left\{\left(1, \tfrac{3}{2}\right) + (t,-t) \mid t \geq 0\right\}\right\} = \left\{\tfrac{5}{2}\right\},$$

which agrees with the direct computation of the subdifferential of $\mu$ at $\overline{x} = 1$. Similarly, (14) gives $\partial^\infty\mu(\overline{x}) = \{0\}$, which also agrees with the direct computation of the singular subdifferential of $\mu$ at $\overline{x} = 1$. We note here that $(1,1) \notin \text{ri}(\text{dom}\varphi_1) \cap \text{ri}(\text{dom}\varphi_2) = \text{ri}(\text{dom}\varphi_2)$. Thus, [24, Theorems 3.3 and 3.5] cannot be employed for this case.

Under the assumption on the continuity of functions $\varphi_i$, we obtain the following results.

**Theorem 4.5**. *Suppose that the constraint mapping $G$ is nearly convex, the functions $\varphi_i$, $i \in I$, are nearly convex, and the optimal value function $\mu(\cdot)$ is finite at $\overline{x} \in \text{dom} M$. Let $\overline{y} \in M(\overline{x})$. Suppose further that the functions $\varphi_i$, $i \in I$, are continuous at $(\overline{x},\overline{y})$, and $(\overline{x},\overline{y}) \in \text{ri}(\text{gph}\, G)$. Then,* (13) *and* (14) *hold.*

*Proof.* For each $i \in I$, by the continuity of the function $\varphi_i$ at $(\overline{x},\overline{y})$, one has

$$((\overline{x},\overline{y}), \varphi_i(\overline{x},\overline{y}) + 1) \in \text{int}(\text{epi}\varphi_i) = \text{ri}(\text{epi}\varphi_i).$$

Then, by [22, Proposition 3.7], one has $(\overline{x},\overline{y}) \in \text{ri}(\text{dom}\varphi_i)$ for all $i \in I$. This, together with the fact that $(\overline{x},\overline{y}) \in \text{ri}(\text{gph}\, G)$, implies that the qualification condition (12) is satisfied. Therefore, by Theorem 4.2, we obtain formulas (13) and (14). □

**Remark 4.6.** As in Remark 3.4, the condition $(\overline{x},\overline{y}) \in \text{ri}(\text{gph}\, G)$ is indispensable in Theorem 4.5. Consequently, [24, Theorem 3.5] appears to require the additional assumption $(\overline{x},\overline{y}) \in \text{ri}(\text{gph}\, G)$.

## 5. Concluding Remarks

In this paper, we have revisited the parametric discrete nearly convex minimax programming problem and refined several recent results on optimality conditions and sensitivity analysis. By establishing a new subdifferential formula for the maximum function of finitely many nearly convex functions under weaker relative interior-type qualification conditions, we have derived necessary and sufficient global optimality conditions for the considered minimax programming problem.

Building upon these calculus results, we have obtained explicit formulas for both the subdifferential and the singular subdifferential of the associated optimal value function. Compared with the recent work of An, Son, and Ngoan [24], our results are established under substantially weaker qualification conditions, thereby extending the applicability of the corresponding optimality conditions and sensitivity formulas. In addition, we have pointed out that an assumption omitted in [24, Corollary 3.2 and Theorem 3.3] is, in fact, indispensable for the corresponding proofs, and we have proposed an appropriate modification.

The results obtained in this paper further demonstrate that refined generalized differential calculus for nearly convex functions can lead to sharper optimality conditions and more general sensitivity results for minimax programming. We expect that the techniques developed here will also be useful in the study of other optimization models involving nearly convex structures.

Several interesting directions deserve further investigation. One is to establish second-order optimality conditions and second-order sensitivity results for parametric nearly convex minimax programming. Another is to extend the present framework to semi-infinite and infinite minimax programming problems, where the objective function is defined as the supremum of infinitely many nearly convex functions. It would also be of interest to investigate analogous problems in Banach spaces and to study stability properties of the corresponding solution mappings under weaker qualification conditions.

## Acknowledgments

This research is funded by Hanoi Pedagogical University 2 Foundation for Sciences and Technology Development under Grant number HPU2.2025-UT-10.